\documentclass[11pt,a4paper]{article}

\usepackage[T1]{fontenc}
\usepackage[utf8]{inputenc}
\usepackage{amsmath,amssymb,amsthm}
\usepackage{newtxtext,newtxmath}
\usepackage[top=2.7cm,bottom=2.8cm,left=2.9cm,right=2.9cm]{geometry}
\usepackage{microtype}
\usepackage[authoryear,round,semicolon]{natbib}
\usepackage{titlesec}
\usepackage{booktabs,tabularx,array}
\usepackage{ragged2e}
\usepackage{enumitem}
\usepackage[dvipsnames]{xcolor}
\usepackage[most]{tcolorbox}
\usepackage{caption}
\usepackage{fancyhdr}
\usepackage{tikz}
\usetikzlibrary{calc,positioning,arrows.meta}
\usepackage[colorlinks=true,linkcolor=black,citecolor=black,urlcolor=MidnightBlue]{hyperref}

\titleformat{\section}{\normalfont\large\bfseries}{\thesection}{0.8em}{}
\titleformat{\subsection}{\normalfont\normalsize\bfseries}{\thesubsection}{0.7em}{}
\titleformat{\subsubsection}{\normalfont\normalsize\itshape}{\thesubsubsection}{0.7em}{}
\titlespacing*{\section}{0pt}{1.6em}{0.7em}
\titlespacing*{\subsection}{0pt}{1.2em}{0.5em}
\titlespacing*{\subsubsection}{0pt}{0.9em}{0.4em}

\newtcolorbox{episode}[1]{enhanced,breakable,
  colback=black!3,colframe=black!60,boxrule=0.4pt,arc=1pt,
  left=8pt,right=8pt,top=7pt,bottom=7pt,
  title={#1},fonttitle=\bfseries\small,coltitle=black,colbacktitle=black!7,
  before skip=10pt,after skip=10pt}

\newtcolorbox{plainbox}[1]{enhanced,breakable,
  colback=white,colframe=black!35,boxrule=0.4pt,arc=1pt,
  left=8pt,right=8pt,top=6pt,bottom=6pt,
  title={#1},fonttitle=\bfseries\small,coltitle=black,colbacktitle=white,
  before skip=8pt,after skip=8pt}

\newcommand{\term}[1]{\textit{#1}}
\newcolumntype{L}[1]{>{\RaggedRight\arraybackslash}p{#1}}
\newcolumntype{Y}{>{\RaggedRight\arraybackslash}X}

\begin{document}

\begin{center}
	{\LARGE\bfseries The Fast-Fooding of Mathematics Education}\\[14pt]
	{\normalsize Changjian Xie\textsuperscript{*}}\\[3pt]
	{\small Department of Applied Mathematics, School of Mathematics and Physics, Xi'an Jiaotong-Liverpool University, Suzhou, 215123, China}\\[6pt]
	{\small $^*$ Corresponding author. Email: \href{mailto:Changjian.Xie@xjtlu.edu.cn}{Changjian.Xie@xjtlu.edu.cn}}\\[10pt]
\end{center}

\vspace{4pt}

\begin{abstract}
\noindent This paper studies the long-standing "fast lane" in mathematics education: memorised rules, answer keys, cramming, computer algebra systems, solution platforms and large language models supply results while skipping the reasoning that underpins them. Instead of seeing this as a generative-AI novelty, it treats the phenomenon as persistent and traces six historical phases of its expansion. The central risk is not speed, but lost dependency: answers become separated from quantifier structure, hypotheses, valid theorems, modelling assumptions and the learner's prior knowledge. Five undergraduate examples demonstrate this: epsilon-delta reasoning, a trace-rank identity, Bayesian diagnosis, a flawed uniform-convergence proof, and the residual-error confusion in iterative solvers. Each example is redesigned to make dependency explicit and assessable. The paper recognises the legitimate benefits of answer-generating tools, presents an evidence-ranked harm taxonomy, offers six actionable design principles, and argues for critical hospitality: a pedagogy avoiding both ban and uncritical surrender, by withholding ready-made answers.

\vspace{6pt}
\end{abstract}

\section{Introduction}

A student photographs a problem at nine in the evening and reads a complete solution nine seconds later. The solution is correct. It is laid out in the order the lecturer would have used, with the substitution made explicit and the final line boxed. The student copies it, understands each line as it is read, and submits it. Nothing in this transaction is obviously wrong, and that is precisely what makes it worth examining: the work is right, the learning is largely absent, and the absence is invisible to everyone involved, including the student.

The episode has ancestors. A pupil in a Venetian \term{abbaco} school in 1450 copying a rule for the rule of three, a candidate for the \term{École Polytechnique} in 1820 memorising a repertoire of examinable tricks, a schoolchild in 1963 filling in the frame of a programmed textbook, a first-year student in 2005 clicking ``show solution'' on an online homework platform, and a student in 2026 asking a conversational model to ``do it step by step'' are participants in the same pedagogical arrangement. A result is obtained; the activity that would have produced it is displaced. What changes across the centuries is the technology of displacement, its price, its speed and its social acceptability. What does not change is the structure of the exchange.

This review takes that structure seriously and gives it a name. \term{Fast-food education} denotes any didactical arrangement in which the product of mathematical work is delivered to the student without the student's participation in the dependencies that make the product valid. Food is the right metaphor because the object in question is prepared elsewhere, standardised, immediately available, cheap enough to be consumed without thought, and nutritionally ambiguous: it will keep you alive and it will not make you strong. It is the wrong metaphor if it is read as an argument against speed, convenience or technology as such, and a substantial part of what follows is devoted to preventing that reading.

First, the phenomenon is old, and its history is not a history of decline but a history of \term{widening}. Each new medium widened the fast lane by removing one more obstacle between the question and its answer: first the need to be present at a lesson, then the need to own a book, then the need to compute, then the need to wait, and finally the need to formulate the question precisely. Histories of mathematics education tend to be written as histories of reform, with periods of enthusiasm and reaction; the history proposed here is orthogonal to that, running underneath the reforms and largely unaffected by them.

Second, the mechanism of harm is specific and can be stated in one sentence: \emph{the answer is a lossy encoding of the argument}. A solution text preserves the sequence of symbols and discards the relations of dependence that give the symbols their force, namely which quantifier binds which variable, which hypothesis licenses which step, which theorems were available at that point in the course, which idealisations were baked into the model, and what the learner would have had to know in order to produce the step rather than recognise it. When the text arrives without these relations, it is not a compressed proof; it is a different object, and the student who possesses it possesses something other than mathematics.

Third, because the harm is a loss of dependency rather than a surplus of speed, the remedies are neither prohibitions nor exhortations. They are designs. A task can be built so that the dependency structure is the thing being assessed; a tool can be built so that it withholds the product and supplies only the next licensed step; a classroom can be run so that thinking is public and slow. None of this requires refusing the technology, and all of it requires more work from teachers than either prohibition or surrender.


Three literatures are used, and they are not usually read together: the history of mathematics education, which supplies the long view and the comparative cases; the didactical tradition descending from Brousseau and Chevallard, which supplies the vocabulary of contracts, situations and transposition; and cognitive and educational psychology, which supplies the experimental record on example-based learning, retrieval, desirable difficulties and cognitive offloading. To these is added the recent empirical literature on generative models in mathematics learning, which is young, fast-moving and, as Section~\ref{sec:harms} argues, weaker than its public reception suggests.

Historical cases were chosen for the clarity with which they display a fast lane and an institutional response to it, not for representativeness; the review is weighted towards European and Chinese materials, which is where the author's reading lies, and it makes no claim to global coverage. Empirical work is cited where it bears on a mechanism, and the strength of the evidence is graded rather than assumed. Where the literature is silent, the paper says so, and Section~\ref{sec:limits} sets out what would have to be known before stronger claims could be made.

One further note on standpoint. The episodes in Section~\ref{sec:episodes} come from the teaching of analysis, linear algebra, probability and numerical mathematics to undergraduates, which is the author's own territory. They are presented as composites: assembled from patterns that recur across the literature and across classrooms, not offered as data from a particular cohort. Their function is analytical. They exist to show what the loss of dependency looks like when it is happening, at the level of a specific line of a specific proof, because at that level the argument either works or it does not, and the reader can check.

\section{The Metaphor, and What It Hides}

\subsection{A rational system and its irrationality}

The vocabulary of fast food entered social theory through Ritzer's account of McDonaldization, which identified four dimensions along which an organisation can be rationalised: efficiency, the optimal means to a chosen end; calculability, the substitution of quantity for quality as the measure of value; predictability, the elimination of variation from the product and the experience of it; and control, the replacement of human judgement by non-human technology \citep{ritzer1993}. Education has been read through this grid for two decades, most directly in the collection edited by \citet{hayes2002}, and the fit is uncomfortably good. Efficiency appears as the credit-hour, the module learning outcome, the timed examination. Calculability appears as the mark, the grade point average, the citation count, the satisfaction score. Predictability appears as the standardised syllabus, the model answer, the rubric. Control appears as the learning management system, the proctoring software, the plagiarism detector, and now the model that produces the expected answer in the expected register.

Ritzer's most useful observation, however, is the one least often quoted: rational systems generate irrationalities of their own, and the irrationality is not an accident but a product. The efficient queue produces the wait. The calculated measure displaces the thing measured. In mathematics education the corresponding irrationality is precise and observable. A student who has optimised the production of correct answers discovers, in the third year, that the optimisation has destroyed the capacity it was meant to serve, and the system must then spend additional resources, in remediation, in repeated teaching, in motivation work, on repairing what the efficiency removed. This is not a moral failure of students. It is the predictable output of a system that rewarded the visible product and could not see the invisible one.

\subsection{Where the metaphor misleads}

Three corrections are needed before the concept can be used analytically.

The first concerns nutrition. Fast food is not bad because it is fast; it is bad because it is engineered for palatability at the expense of substance, and because it is consumed in conditions that make reflection impossible. Some fast things are excellent. Fluency in arithmetic, the automatisation of algebraic manipulation, the ability to recall a definition without reconstruction: these are genuine goods, and the cognitive literature is unambiguous that they are acquired through practice that looks, from a distance, like drill \citep{sweller1988,ritson2015}. A critique that treats all rapid acquisition as suspect will be, and deserves to be, ignored by teachers.

The second concerns agency. In the food case the consumer chooses the meal. In the pedagogical case the arrangement is usually designed by someone else: the platform, the textbook, the assessment regime, the institution. Students respond rationally to the incentives they are given. If a course assesses the final answer and nothing else, then obtaining the final answer by the cheapest available route is not cheating but compliance. The design of the incentive is the teacher's responsibility, and the fastest way to change student behaviour is to change what counts as evidence of learning.

The third concerns novelty. Because the current discussion is dominated by generative models, there is a temptation to treat the phenomenon as beginning in November 2022 and to look for remedies specific to language models. Both moves are mistakes. The remedies that work on a model are the remedies that worked on an answer key, because the underlying structure is the same; and a remedy designed only for the current generation of models will be obsolete within two years, whereas a remedy aimed at dependency will not be.

\subsection{Dependency: a working definition}

It is convenient to have a term for what is lost, and \term{dependency} is used here in a deliberately broad sense covering five kinds of relation that any mathematical result carries.

\begin{enumerate}[label=(\roman*),leftmargin=1.6em,itemsep=1pt,topsep=2pt]
\item \emph{Logical dependency.} Which quantifier binds which variable, in what order, and over what domain; which hypotheses are used where; what happens if one is dropped.
\item \emph{Local dependency.} Which theorems, definitions and conventions are available at this point in this course, and which are not. A proof that is valid in a research paper may be inadmissible in a second-year lecture theatre, and the difference is pedagogical, not mathematical.
\item \emph{Epistemic dependency.} The warrant: why the move is legitimate, what would count as a counterexample, how the result could fail.
\item \emph{Modelling dependency.} Which idealisations were made before the mathematics began, and therefore what the result is a result \emph{about}.
\item \emph{Personal dependency.} What the particular learner would have had to know, and to have done, in order to arrive at the step rather than to recognise it.
\end{enumerate}

The claim of this review is that fast-food education is best characterised not by its speed, nor by its technology, but by the systematic severing of these five relations, and that the severing is what does the pedagogical damage. Speed is merely the symptom that makes the severing pleasant. A student who takes three days to copy a proof out of a library book without understanding it has eaten exactly the same meal, more slowly.

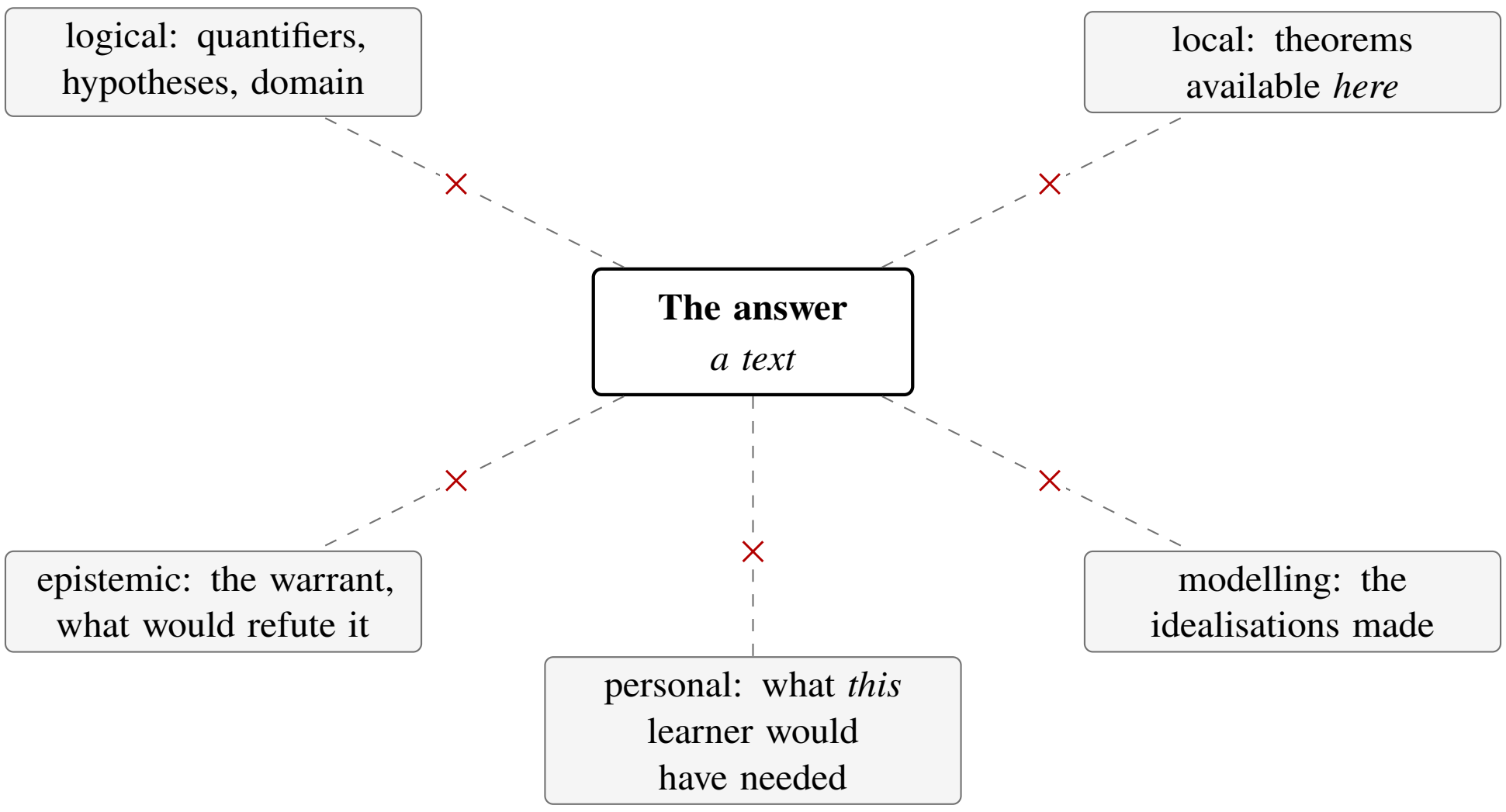
\begin{figure}[tb]
\centering
\begin{tikzpicture}[font=\footnotesize,
  dep/.style={draw=black!55,rounded corners=2pt,fill=black!4,inner sep=3.5pt,align=center,text width=3.3cm},
  ans/.style={draw,thick,rounded corners=2pt,fill=white,inner sep=6pt,align=center,text width=2.3cm}]
\node[ans] (A) at (0,0) {\textbf{The answer}\\[1pt]\itshape a text};
\node[dep] (Q) at (-4.6,2.3) {logical: quantifiers,\\ hypotheses, domain};
\node[dep] (T) at (4.6,2.3) {local: theorems\\ available \emph{here}};
\node[dep] (W) at (-4.6,-2.3) {epistemic: the warrant,\\ what would refute it};
\node[dep] (M) at (4.6,-2.3) {modelling: the\\ idealisations made};
\node[dep] (L) at (0,-3.4) {personal: what \emph{this}\\ learner would have needed};
\foreach \n in {Q,T,W,M,L}{%
  \draw[dashed,black!55] (A) -- (\n);
  \node[text=red!70!black,fill=white,inner sep=0.6pt] at ($(A)!0.55!(\n)$) {\small$\times$};}
\end{tikzpicture}
\caption{The five dependencies of a mathematical result, and what the delivered answer does to them. The relations survive in the text as conventions, and vanish from the learner as knowledge. The crosses mark the severance that defines fast-food education; they are drawn on the edges, not on the nodes, because nothing has been falsified.}
\label{fig:dep}
\end{figure}

Figure~\ref{fig:dep} is the paper's central diagram, and it explains why detection is so hard. Nothing in the artefact is wrong. The severed edge leaves no trace in the product; it leaves a trace only in the learner, and only later, in the third-year course where the dependency is needed and is not there.\section{Six Layers of the Fast Lane}

The history that follows is not a history of teaching methods. It is a history of the \emph{interfaces} between a mathematical question and its answer, and of what each interface made it unnecessary to do. Periodisation is a convenience, and the layers overlap: the abbaco rule and the chat interface coexist in the same department today. What changes is which layer is dominant, and therefore what the typical student's default route to an answer looks like.

\subsection{Rules without reasons: the ancient and medieval rule-text}

The oldest surviving mathematical teaching texts are recipe books. The Rhind papyrus, copied around 1650 BCE from an older document, presents its problems in a form that any modern reader of cookery books will recognise: a stated quantity, a sequence of operations, a result, and the injunction \term{do thus}. There is no statement of a general theorem, no argument that the procedure must work, and no indication of the conditions under which it fails. It is a technology of calculation, and a highly successful one: the procedures for unit fractions and for the arithmetic of granaries are correct, and correctness is what a scribe needed.

The contrast with the Euclidean tradition is usually drawn as a contrast between empirical and deductive mathematics, and that is right but not quite to the point. The relevant contrast for this review is pedagogical. \emph{Elements} is a teaching text, and its pedagogy is the pedagogy of the dependency: each proposition states what it assumes, cites the earlier results it uses, and derives its conclusion in a sequence that can be checked by a reader who has followed the sequence. The text is slow by construction, and its slowness is the curriculum. A student who reads only the enunciations of the propositions possesses a list of facts; a student who has worked through the dependencies possesses a discipline.

The Chinese tradition complicates the picture in a way that is worth pausing over. \emph{The Nine Chapters on the Mathematical Art}, compiled around the first century CE, is algorithmic in form: methods are given for the extraction of roots, the solution of systems by what is essentially Gaussian elimination, the evaluation of $\pi$, and the handling of excess and deficiency. Read as a collection of rules, it is a rule-text. Read with the commentary of Liu Hui, written in 263 CE, it is something else: the commentary supplies the reasons, defends the procedures, and occasionally generalises them. The lesson is that rule and reason are not properties of a genre but of a \emph{reading}, and that the same artefact can support a fast lane or a slow one depending on whether the justification travels with it. This will matter when we come to the modern textbook, which is a rule-text with the reasons moved to an appendix that nobody assigns.

The medieval Islamic and Latin traditions continued the pattern, with an instructive twist. Al-Khwarizmi's \emph{al-jabr}, written around 820 CE, presents its procedures rhetorically, in prose, and accompanies each with a geometric justification: complete the square, and see the square complete. The justification is not a proof in the Euclidean sense, but it is a dependency made visible, and it is placed where the student will meet it. By the time the same material reaches the commercial arithmetic schools of fourteenth-century Italy, the justification has often been dropped, and for a defensible reason: the \term{abbaco} schools existed to train merchants, merchants needed reliable procedures, and the market did not pay for proof. The first documented fast-food curriculum was, in other words, a vocational one, and it was not irrational. It produced exactly what its clients wanted.

\subsection{The examination economy}

The decisive change was not intellectual but institutional. When access to offices, ranks and livelihoods is allocated by examination, the examination becomes the curriculum, and a market appears for anything that shortens the distance between the candidate and the pass mark.

The Chinese examination system, which ran in recognisable form from the seventh century to 1905, is the largest and longest experiment in this logic ever conducted. Its content was primarily canonical and literary rather than mathematical, and its characteristic product, the stylised eight-legged essay, was a form optimised for the demonstration of competence under time pressure rather than for the pursuit of a question. It is not necessary to moralise about this to draw the lesson: an assessment instrument of sufficient consequence will generate a genre of preparation adapted to the instrument, and the genre will survive the reform of the instrument by at least a generation.

In Europe the mathematical case is sharper because mathematics became an instrument of selection. The competitive entrance examinations of the \'Ecole Polytechnique, established in 1794 and formalised in the following decades, created for the first time a mass demand for the solution of hard problems under examination conditions, and with it a demand for the techniques of rapid solution. \citet{karp2026}, tracing the career of ``problem solving'' in the curriculum, notes that the emergence of examinations shifted attention towards the question of how a problem is to be solved on the day, and that this shift was general, not local to France. The British variant is recorded in the language itself: \term{cram}, in the sense of intensive last-minute study, and \term{crammer}, for the tutor who supplies it, enter English usage in the early nineteenth century, at exactly the moment when competitive examinations for the civil service and the universities created a market for them.

Two structural features of this economy deserve emphasis, because both recur in the present. The first is that the commodity sold is not knowledge but \emph{technique under constraint}: how to recognise which of a finite repertoire of standard problems is in front of you. The second is that the seller is often a teacher, and the sale is often invisible: the crammer is paid to produce results, and results are measured by the instrument. When the same person is asked to certify learning and to accelerate its appearance, the conflict of interest is structural, and no amount of individual virtue resolves it.

\subsection{Industrial drill and the machine that answers}

The early twentieth century added two ingredients: a psychology of practice and a technology of delivery.

Thorndike's connectionism supplied the psychology. On his account, learning is the strengthening of bonds between situations and responses, and the strengthening is achieved by repetition with reward; understanding, in the sense of a grasped relation, is not a separate faculty but a by-product of sufficiently connected bonds \citep{thorndike1913}. This view underwrote the arithmetic drill of the period, the multiplication tables recited under time pressure, and the doctrine of mental discipline that had organised the classical curriculum. It also, and this is less often remembered, killed that doctrine: Thorndike and Woodworth's studies of transfer found far less generalisation than the doctrine required, which is why the justification of mathematics in the curriculum shifted, over two generations, from ``it trains the mind'' to ``it is useful'' \citep{thorndike1913}.

The technology arrived in three steps, and the steps are instructive. Pressey's testing machine of the 1920s presented multiple-choice items and recorded answers, automating the marking rather than the teaching. Skinner's teaching machine of 1954, and the programmed instruction that followed, automated something more interesting: it required the student to \emph{produce} a response before the correct answer was revealed, on the behaviourist principle that the emission of a response is what gets reinforced \citep{skinner1954,skinner1968}. Programmed instruction broke a subject into small steps, each of which asked a question whose answer the student had to construct, and only then confirmed it.

It is worth being precise about what happened next, because the difference between Skinner's machine and a modern answer engine is the difference on which this paper turns. Both are machines for the delivery of answers. Skinner's machine is built so that the answer arrives \emph{after} the student's attempt, in a form small enough that the attempt is nearly always successful, and with the confirmation functioning as reinforcement. The modern engine is built so that the answer arrives \emph{instead of} the attempt, at whatever grain the student requests, and with no record of what the student did. One is a device for making practice efficient; the other is a device for making practice unnecessary. The behaviourist tradition, whatever else may be said of it, understood that the response had to occur.

Keller's Personalised System of Instruction, developed in the late 1960s, carried the same logic into higher education with an insistence on mastery at each unit and on student proctors rather than lecturers \citep{keller1968}. Its fortunes are a useful corrective to narratives of inevitable progress: it worked, in the sense of producing measurable learning gains, and it did not spread, because it was expensive in exactly the resource that institutions do not have, which is staff time.

\subsection{Reform, counter-reform, and the quick fix}

The postwar period supplies the clearest case of fast-food thinking at the level of \emph{policy} rather than practice. The launch of Sputnik in 1957 produced, within a year, a conviction that the curriculum was the problem and that a new curriculum would be the solution. The School Mathematics Study Group in the United States, and parallel projects in Britain and Europe, produced textbooks organised around structure, sets, functions and the vocabulary of algebra, in the belief that the deep grammar of mathematics could be taught to children directly \citep{bruner1960}. The failure is well documented and its causes are contested, but one cause is not: the reform replaced one kind of rule-following with another. Students who could not see why the set of all sets is not a set were asked to manipulate its notation, which is a fast lane wearing the clothes of rigour. Kline's polemic, published in 1973, made the point with more force than fairness \citep{kline1973}.

The reaction, ``back to basics'', was itself a quick fix, and the cycle continued through \emph{A Nation at Risk} in 1983, the standards movement from 1989, and the curriculum wars of the 1990s. The relevance to this review is not that any of these reforms was wrong in its diagnosis. It is that the \emph{form} of the response was consistently the same: change the content, change the sequence, change the vocabulary, and expect the pedagogy to follow. It rarely follows. A curriculum is a plan for a practice, and a plan does not teach.

\subsection{From the calculator to the platform}

The calculator debate of the 1970s is the first modern round of a dispute that is now permanent, and its terms have hardly changed. If the machine performs the operation, is the operation still part of the education? The arguments on each side were, and remain, respectable. Removing computation frees attention for structure, which is a real cognitive economy \citep{sweller1988}. Removing computation removes the experience through which structure is normally felt, which is also real. The empirical resolution, such as it is, is that the answer depends on what is assessed: where examinations tested computation, calculators were banned; where they tested modelling, they were permitted. The instrument decided the pedagogy.

Computer algebra systems in the 1980s and 1990s generalised the question from arithmetic to symbol manipulation, and intelligent tutoring systems generalised it to feedback. The Cognitive Tutor, built on Anderson's ACT-R architecture, modelled the student's production rules and intervened when the model diverged from the student's path \citep{anderson1995}; ALEKS, developed from knowledge-space theory in the same decade, diagnosed which knowledge states a student had attained and prescribed accordingly. The meta-analytic record on such systems is genuinely positive but modest: \citet{kulik2016} report a mean effect around a third of a standard deviation across studies of intelligent tutoring in mathematics, with considerable heterogeneity; \citet{ma2014} reach similar conclusions. VanLehn's careful comparison of human tutors, intelligent tutors and other tutoring systems found something more interesting than a ranking: the amount of interactivity did not predict outcomes as expected, and what mattered was the granularity of feedback and the content covered \citep{vanlehn2011}. Machines that give better feedback do better, which is unsurprising, and machines that give the answer do not. The optimists of the same period expected something larger: that access to powerful representations would transform understanding by itself. Perkins named the expectation the \term{fingertip effect}, the belief that information at one's fingertips would be converted into knowledge by the act of access, and Cuban's study of classrooms found the technology mostly used to sustain existing practice rather than to change it \citep{perkins1992,cuban2001}.

The platform economy of the 2000s industrialised the answer. Online homework systems, from the late 1990s, automated the checking of the final line and thereby taught a generation of students that mathematics consists of a sequence of boxes to be filled. Solution sites assembled libraries of worked answers, indexed by textbook and exercise number, so that the exercise became a lookup. Photographic solvers from the mid-2010s removed the last friction, the need to type. Each step was an improvement in access and a regression in dependency, and each was justified by the same sentence: the student can look at the solution and learn from it. Sometimes this is true. The conditions under which it is true are, as Section~\ref{sec:why} will argue, narrow, specific and almost never stated.

The pandemic of 2020 did not create a new layer so much as force every institution to inhabit the existing one at once. Teaching moved to video, assessment moved online, and the answer moved to wherever it could be found. Contract cheating, already an industry, expanded \citep{bretag2019}, and the institutional response, largely detection, taught students that the game was adversarial. The pedagogical cost of that framing has not yet been counted.

\subsection{The generative turn}

The conversational model is continuous with all of this and discontinuous in three respects that matter for teaching.

It is continuous because it delivers the answer without the labour, as every previous layer did. It is discontinuous because it delivers the \emph{reasoning} as well, in the register of a textbook, adapted to the phrasing of the question, at whatever level of detail is requested. The student no longer needs to find the solution; the student needs only to describe the problem, and increasingly not even that, since the photograph suffices.

The second discontinuity is that the explanation, which was the teacher's peculiar possession, is now available privately, at two in the morning, without the social cost of admitting confusion. This is a substantial and underrated good, and Section~\ref{sec:gains} defends it. It is also the mechanism by which the teacher's diagnostic function is disabled: the student who would have asked a question in class, and in asking it revealed a misunderstanding, now asks a model, receives a fluent answer, and reveals nothing.

The third discontinuity is capability. Early evaluations found language models weak on competition mathematics but fluent on routine exercises, which is exactly the profile that matters for coursework \citep{frieder2023}. Subsequent generations improved rapidly on both, and by the mid-2020s the models could produce passable solutions to many undergraduate exercises, competent code, and plausible proofs. The capability frontier moves faster than the literature that evaluates it, which is why this review declines to make claims about what a particular model can do and confines itself to claims about what a particular \emph{design} does.

\citet{kasneci2023} mapped the opportunity and risk space early and accurately: personalisation, feedback, teacher relief on one side; over-reliance, misinformation, assessment invalidity and equity on the other. Almost every subsequent paper has elaborated one cell of that map. The contribution this review attempts is different: to explain why the same tool belongs on both sides of the map, and what determines which side a given use falls on.

\begin{table}[t]
\centering
\caption{Six layers of the fast lane. Each row records an interface between question and answer, the labour that the interface made unnecessary, the critique it attracted at the time, and the response of institutions. The final column is the one that matters for practice: what the layer established that later layers inherited.}
\label{tab:layers}
\scriptsize
\setlength{\tabcolsep}{4pt}
\renewcommand{\arraystretch}{1.13}
\begin{tabularx}{\textwidth}{@{}L{1.7cm}L{3.0cm}L{2.3cm}L{2.55cm}Y@{}}
\toprule
\textbf{Period} & \textbf{Emblematic artefact} & \textbf{Labour economised} & \textbf{Critique at the time} & \textbf{Response, and what it left behind} \\
\midrule
c.\,1650 BCE -- 300 CE & Rhind papyrus; \emph{Nine Chapters} and its commentaries & Demonstration; statement of conditions & None recorded; the commentary tradition supplied reasons where it chose & Justification became a separate genre, attached to rules at the discretion of the commentator \\
9th--15th c. & \emph{al-jabr}; Italian \emph{abbaco} schools & Proof, replaced by worked example & Scholarly complaint that merchants' arithmetic was rule without reason & A vocational curriculum that was efficient and defensible, and that set the pattern for commercial mathematics teaching \\
7th c.--1905; 19th c. Europe & Examination halls; the professional crammer & Understanding, replaced by examinable technique & Cramming as a vice of the age; Matthew Arnold's complaint against examination culture & Assessment became the de facto curriculum; a market in technique appeared and never left \\
1900--1955 & Drill books; Pressey's testing machine & Meaning, replaced by habit & Progressive critique of mechanical arithmetic & Behaviourism supplied the theory; the machine automated marking, not teaching \\
1954--1975 & Skinner's teaching machine; programmed texts; Keller's PSI & The teacher's judgement, replaced by a step sequence & Fears of mechanised learning; later, of formalism & The first design in which the response had to precede the answer; mastery learning demonstrated and abandoned as too costly \\
1957--1990 & SMSG textbooks; ``back to basics''; \emph{A Nation at Risk} & Not labour but thought: reform as substitute for pedagogy & Kline's polemic; the curriculum wars & A permanent cycle of content reform with little change in classroom practice \\
1975--2000 & Calculator; Derive, Mathematica, Maple & Computation & ``Will they still be able to do it?'' & Assessment decided the question case by case; the argument moved from arithmetic to algebra \\
1995--2019 & Online homework; Cognitive Tutor, ALEKS; MOOC; solution sites; photographic solvers & Feedback, then search, then typing & ``Clicking through''; contract cheating; the oversold classroom & Moderate, real gains from well-designed tutoring; an answer economy indexed by textbook exercise number \\
2020--2022 & Emergency remote teaching & Presence, then submission & Integrity panic; learning loss & Detection-based integrity regimes, and an adversarial framing that has outlived its occasion \\
2022-- & Conversational and multimodal models & The derivation itself; also the explanation & ``Students no longer think''; capability anxiety & Still open. The design question, whether the tool withholds the product, has barely been asked \\
\bottomrule
\end{tabularx}
\end{table}

The pattern in Table~\ref{tab:layers} is not one of steady decline. Two rows in particular resist the narrative. Skinner's machine and the mastery systems that followed it were attempts to make the fast lane \emph{require} the student's response, and they failed commercially rather than pedagogically. And the intelligent tutoring systems of the 1990s produced measurable learning gains, precisely because they were designed around diagnosed error rather than around answer delivery. The technology was never the obstacle. The design was, and the design is ours.\section{Why the Ready-Made Answer Fails, and When It Does Not}
\label{sec:why}

\subsection{The cognitive account: what generation buys that recognition does not}

The experimental literature on learning from examples is unusually clear, and unusually easy to misread.

Worked examples help novices. \citet{sweller1985} showed that students learning algebra from worked examples outperformed students who solved an equivalent number of problems, because problem solving consumes working memory on means--ends search that could have been spent on schema construction \citep{sweller1988}. This result is often quoted in defence of the ready-made answer, and it does not support that defence, for a reason internal to the design of the studies: the worked example was \emph{studied}, not copied, and it was followed by practice on problems of the same type. The example is a scaffold for a subsequent act of production, not a substitute for it.

The generation effect points the other way. Material that the learner produces is remembered and understood better than material the learner reads, even when the produced version is inferior \citep{slamecka1978}. Self-explanation studies make the mechanism visible: students who explain a worked example to themselves learn far more from it than students who read it twice, and the difference lies in the inference work that explanation forces \citep{chi1989}. A model that supplies the explanation performs, on the student's behalf, precisely the operation that would have produced the learning.

Desirable difficulties generalise the point \citep{bjork2011}. Retrieval rather than review \citep{roediger2006}, spacing rather than massing, interleaving rather than blocking, generation rather than presentation: each of these makes performance during learning \emph{worse} and retention and transfer \emph{better}. The signature of a desirable difficulty is that it degrades the visible product while improving the invisible one, which is exactly the signature that an assessment regime based on visible products cannot detect and will therefore punish.

Cognitive offloading supplies the mechanism at the level of the individual \citep{risko2016}. People reliably externalise cognitive demand when the external resource is available, and they do so rationally: offloading is efficient. The question is not whether students will offload but what remains in the head when they do. Offloading a phone number is harmless. Offloading the construction of a proof is not, because the construction \emph{is} the competence, and there is no residue once it is gone.

Productive failure completes the picture from the other direction. \citet{kapur2008} found that students who attempted a problem before instruction, and failed at it, learned the subsequent instruction better than students who received instruction first, provided the failure was followed by consolidation. The failure is productive because it generates the \emph{need} for the structure that the instruction supplies. A student who receives the answer first never generates the need, and the instruction that follows has nothing to attach to.

One qualification must be stated plainly, because it bounds the whole critique. The expertise reversal effect shows that scaffolding which helps novices can hinder experts, and that the optimal amount of guidance depends on prior knowledge \citep{kirschner2006}. Fast-food education is therefore not uniformly harmful; it is harmful when it is applied to learners who are at the stage where the displaced activity is the one that would have built the competence. For a research student checking an integral, the model is a calculator. For a first-year student meeting the integral, it is an amputation.

\subsection{The epistemological account: the answer is not the object}

Mathematics is a discipline of relations. Its objects are not numerals but structures, and its characteristic act is not the production of a value but the establishment of a necessity. This is not a philosophical decoration; it has consequences for what can be assessed and what can be taught.

Skemp's distinction between instrumental and relational understanding remains the cleanest statement of the difference \citep{skemp1976}, and the research programme that followed it made the same distinction the organising principle of a generation of work on learning with understanding \citep{hiebert1992}. Instrumental understanding is knowing that this rule produces that answer; relational understanding is knowing why. The instrumental learner can pass examinations and cannot extend, because extension requires knowing which features of the situation the rule depended on. Skemp's own example, the invert-and-multiply rule for division by a fraction, is worth retaining because it shows that the two understandings are not stages of one development but different cognitive objects, and that the instrumental one is genuinely useful and genuinely limited.

Lithner's distinction between imitative and creative reasoning formalises the same contrast for problem solving \citep{lithner2008}. Imitative reasoning proceeds by matching the task to a remembered template and executing it; it is what most students do most of the time, and it is what most examinations reward. Creative reasoning is anchored in intrinsic mathematical properties and involves the construction of a locally new argument. The two are not distinguished by difficulty. A hard problem solved by a memorised technique is imitative; an easy problem solved by an argument invented on the spot is creative. The distinction matters here because the answer-generating tool is, structurally, an engine of imitative reasoning: it returns a template that fits the surface of the request. What it cannot do is make the student's reasoning creative, because creativity in this sense is a property of the student's activity, not of the text.

Proof, finally, is not a ritual attached to results but the form in which mathematical knowledge is warranted. \citet{thurston1994} describes the mathematician's actual practice as a matter of understanding, of generating new questions, of communication with a community, and places formal proof within that practice rather than above it. \citet{rav1999} asks why we prove theorems and answers with a list of functions: verification, explanation, communication, discovery, systematisation, intellectual challenge. Of these, verification is the only one that a delivered answer can perform, and it is the least educational. Polya's fourth stage, looking back at a finished solution to examine it, is precisely the stage that a delivered answer forecloses \citep{polya1945}. A student who receives a correct answer has had the theorem verified and has received none of the explanation, none of the communication, and none of the challenge that the proof existed to provide.

\subsection{The didactical account: the contract, and the Topaze effect at scale}

The French didactical tradition supplies the sharpest tools for describing what goes wrong, because it studies the classroom as a system of implicit obligations rather than as a container for individuals.

Brousseau's \term{didactical contract} is the set of reciprocal expectations, mostly unstated, that govern what teacher and student owe each other in a mathematics lesson \citep{brousseau1997}. Its central concept is \term{devolution}: the teacher must arrange for the student to take responsibility for the problem, to accept it as \emph{their} problem, with its uncertainty intact. Devolution is fragile. If the teacher answers too readily, or narrows the question until only one move remains, the student's responsibility evaporates and the mathematical content with it. Brousseau named two characteristic pathologies. In the \term{Topaze effect}, the teacher, anxious that the student succeed, asks a sequence of questions so constrained that the answer is forced, so that the student appears to have solved a problem that has been emptied of its content. In the \term{Jordan effect}, the teacher's own uncertainty is treated as the object of study, and the mathematics disappears into the guessing of what the teacher wants.

The argument of this review is that a conversational model is the limiting case of the Topaze effect, operating continuously and privately. The model's objective, in the ordinary use case, is to produce the text that satisfies the request; it has no stake in the student's uncertainty and no capacity to protect it. Ask it a half-formed question and it will complete the question for you, which is the Topaze move performed before the student has even formulated the problem. The result is a perfect fit between demand and supply, and the disappearance of the gap in which learning occurs.

Chevallard's \term{didactical transposition} adds the institutional dimension: the knowledge that arrives in the classroom is not the knowledge of the discipline but a transformation of it, produced by the institution's need to be teachable and examinable \citep{chevallard1991}. Transposition always loses something. What the model adds is a second transposition, performed outside the institution and unaccountable to it, whose selection criteria are not pedagogical at all but conversational: what reads as a complete answer to this prompt. The student then receives a doubly transposed object, with no indication of what was removed at either stage.

\subsection{The metacognitive account: fluency mistaken for knowledge}

Self-regulated learning depends on accurate monitoring: the learner must be able to judge whether they know something, and to allocate effort accordingly \citep{zimmerman2002}; it also depends on a sense of ownership over the work, which is difficult to sustain when the work is not one's own \citep{ryan2000}. Judgements of learning are, however, strongly influenced by fluency. Material that is easy to process feels learned; material that is difficult feels unlearned, whether or not it is \citep{bjork2011}. A fluent, well-formatted, immediately comprehensible solution is therefore the ideal stimulus for a monitoring error. It reads easily, so it feels understood, so no further effort is allocated, so nothing is consolidated, and the student is left with a strong sense of competence and no competence.

The recent experimental work on generative tools documents exactly this. \citet{fan2024} report that learners using a generative assistant showed higher motivation and better immediate task performance alongside lower engagement in the cognitive processes that produce durable learning, a pattern they call \term{metacognitive laziness}: the delegation of not only the answer but the monitoring of one's own understanding. \citet{bastani2024}, in a large field experiment in secondary mathematics, found that access to a general-purpose model improved performance on practice problems while it was available and \emph{depressed} performance on subsequent examinations when it was withdrawn, with the largest declines among students who had used it most. \citet{kosmyna2025}, in a small electroencephalographic study, report reduced neural engagement in essay writing with model assistance, a result that should be treated as suggestive rather than conclusive but that is consistent with the behavioural findings.

A survey of knowledge workers using generative assistants reports the same asymmetry outside education: less critical effort, and greater confidence in the result \citep{lee2025}. The asymmetry is the point. Assistance improves the product and degrades the residue, and the product is what everyone can see.

\subsection{The social account: learning as participation}

Mathematics is learned in a community, and the community's characteristic activity is public justification: saying a thing out loud, in front of people who may disagree, and being answerable for it. Lave and Wenger's account of legitimate peripheral participation describes how newcomers become members of a practice by taking part in it, initially at the edges, with the participation itself doing the work that instruction cannot \citep{lave1991}. The whiteboard argument, the study group in which someone is wrong and everyone finds out, the seminar in which a proof is dismantled in public: these are not inefficient versions of private study. They are the practice.

A private oracle changes the economy of that practice in ways that are rarely considered. If every member of a study group can obtain the answer independently, the group's reason to argue disappears, and with it the occasion on which mathematical claims are tested against other people. The student who would have been corrected in the corridor at eleven at night is not corrected, because nobody is in the corridor. What is lost is not information, which is abundant, but the social discipline of being wrong in front of others, which is scarce, and which is the mechanism by which mathematics becomes a form of life rather than a body of results.

There is a temporal dimension to this that connects directly to the comparison with short-form video. Attention is not a container but a policy, and the policy is trained by the medium in which it is exercised. The economics of short-form video are built on variable-ratio reinforcement, minimal context, and the elimination of the interval between question and resolution; the result is a well-documented cost in sustained attention and in tolerance for the uninteresting middle of a task \citep{ophir2009,mark2008}. Mathematical work is almost entirely the uninteresting middle. The integral that takes forty minutes, the proof that resists for a day, the numerical experiment that fails for a week: these require a tolerance for unresolved states that a diet of instant resolution actively erodes. Understanding sediments. It does not download.

\subsection{When the ready-made answer helps}

The critique would be dishonest if it stopped there, and the empirical record does not support a blanket condemnation.

Three conditions, drawn from the literature, seem to make an answer-generating tool genuinely educative. First, the tool must be \emph{constrained to withhold}: it supplies the next licensed step rather than the whole solution, and it requires the student's attempt before supplying anything. The randomised trial by \citet{kestin2024}, in which a pedagogically constrained tutor produced larger learning gains than carefully designed active learning in a physics course, is the strongest available evidence that design, not technology, is the operative variable. Second, the tool must be used \emph{after} the student has a stake in the problem, whether through an attempt, a conjecture or a failure; this is the productive-failure finding applied to tool use. Third, the tool's output must become an \emph{object} of study rather than a substitute for work: the student must audit it, test it, find its assumption, break it.

Where these three conditions hold, the model is a tutor. Where they do not, it is a vending machine. The same weights serve both, and the difference is entirely in the interface and the task.\section{Five Episodes}
\label{sec:episodes}

The abstractions of the previous section become usable only when they are attached to particular lines of particular arguments. The five episodes below are composites of a familiar kind; each presents a task, the form of the answer that arrives, and the questions that the answer cannot survive. The questions are the substance. They are what a teacher would ask if the teacher had the time, and they are what an assessment would contain if the assessment were designed around dependency rather than around products.

\subsection{The quantifier that did not travel}

\begin{episode}{Episode 1. An $\varepsilon$--$\delta$ proof in first-year analysis}
\textbf{Task.} Using the definition of a limit, prove that $\lim_{x\to 2}x^{2}=4$.

\textbf{What arrives.} A solution of the standard form: let $\varepsilon>0$; set
\[
\delta=\min\left\{1,\frac{\varepsilon}{5}\right\};
\]
then for $0<|x-2|<\delta$ we have $|x+2|=|(x-2)+4|\le |x-2|+4<5$, hence
\[
|x^{2}-4|=|x-2|\,|x+2|<5\delta\le \varepsilon .
\]
Every line is correct. The submission will be marked correct by any human marker and by any automated checker, and it is not evidence of understanding.
\end{episode}

The proof contains a device that the student has almost certainly not invented: the split into two regimes, the arbitrary constant $1$, and the number $5$. Each of these is a dependency made numerical. The number $5$ is not a property of the function at $2$; it is a bound on the \emph{other} factor, valid on a neighbourhood whose radius we chose. The minimum is not decoration; it is the mechanism that keeps the choice of neighbourhood and the choice forced by $\varepsilon$ from interfering with each other. A student who can reproduce the calculation and cannot explain the device has learned a ritual.

Four questions separate the two cases, and each probes one edge of Figure~\ref{fig:dep}.

\begin{enumerate}[label=(\roman*),leftmargin=1.9em,itemsep=2pt,topsep=3pt]
\item \emph{Why $\min\{1,\varepsilon/5\}$ and not simply $\varepsilon/5$?} The answer requires recognising that the estimate $|x+2|<5$ is conditional on $|x-2|<1$, and therefore that the two conditions must be imposed simultaneously. A student who says ``because it is safer'' has the form without the function.
\item \emph{Where would the $5$ become a $7$?} The correct response is that the same argument at $x\to 3$ bounds $|x+3|$ by $7$ on the unit neighbourhood. The question tests whether the constant was understood as a bound on a factor or as a feature of the exercise.
\item \emph{Take $\varepsilon=10^{-3}$. Produce a $\delta$ and verify the inequality at $x=2.001$.} Numerical instantiation is where symbolic understanding is either present or absent, and it is cheap to assess.
\item \emph{Now prove that $x\mapsto x^{2}$ is uniformly continuous on $[0,2]$.} This is the same technique one level up, and the same device works, but the constant must now be independent of the point, which forces the student to see what the constant was doing. On $\mathbb{R}$ the claim fails, and the failure is instructive.
\end{enumerate}

\textbf{Diagnosis.} The delivered answer severs the logical dependency (the order of the quantifiers and the conditional structure of the estimate) and the personal dependency (the student has not chosen the constant, so has not experienced the choice). What remains is a sequence of true statements. This is the paradigm case: nothing is false, and the mathematics has left the room.

\textbf{Redesign.} Reverse the order of instruction for one week. Students first build a table: for a given $\varepsilon$ and a given $x$, produce a $\delta$ and verify the inequality numerically, with no symbols. They then hunt the constant: for $f(x)=x^{3}$ at $a=2$, find the bound on $|x^{2}+2x+4|$ and defend it. Only then is the two-regime template introduced, and it is introduced as the general form of what they have already done. The assessment is a five-minute oral defence of one problem from the set, chosen by the examiner.

\subsection{Correct, and therefore unusable}

\begin{episode}{Episode 2. A trace--rank identity in linear algebra}
\textbf{Task.} Let $A\in M_{n}(\mathbb{R})$ with $A^{2}=A$. Prove that $\operatorname{rank}(A)=\operatorname{tr}(A)$.

\textbf{What arrives.} Since $A^{2}=A$, the polynomial $x^{2}-x=x(x-1)$ annihilates $A$. Its roots are distinct, so the minimal polynomial has distinct linear factors and $A$ is diagonalisable. The eigenvalues of $A$ therefore lie in $\{0,1\}$, and in a diagonal form the trace is the number of ones, which is the rank. Hence $\operatorname{tr}(A)=\operatorname{rank}(A)$.
\end{episode}

This answer is a valid proof. It is also, for the course in which the exercise is set, inadmissible, and the inadmissibility is the pedagogical content of the episode.

Three dependencies are violated at once. The diagonalisability criterion (distinct roots of the minimal polynomial) is proved, if at all, three weeks later. The identification of the trace with the sum of the eigenvalues presupposes that the trace is invariant under similarity, which is usually established after this exercise, and presupposes a basis of eigenvectors whose existence is exactly what has not yet been shown. And the argument gives the student no access to the reason the identity is true, which is a statement about the geometry of a projection: $A$ fixes its image pointwise and annihilates its kernel, so the trace, being the sum of the diagonal entries in a basis adapted to the decomposition, counts the fixed directions.

The course-available proof is two lines longer and infinitely more instructive. Write $V=\mathbb{R}^{n}$ and observe that every $v\in V$ decomposes as $v=Av+(v-Av)$, with $Av\in\operatorname{im}A$ and $A(v-Av)=Av-A^{2}v=0$. If $w\in\operatorname{im}A\cap\ker A$, then $w=Au$ for some $u$ and $0=Aw=A^{2}u=Au=w$, so the sum is direct. Choose a basis of $\operatorname{im}A$ followed by a basis of $\ker A$; in that basis $A$ has block form $\operatorname{diag}(I_{r},0)$ with $r=\operatorname{rank}(A)$, whence $\operatorname{tr}(A)=r$. The proof uses rank--nullity and the definition of a direct sum, and nothing else.

Three probes distinguish the two.

\begin{enumerate}[label=(\roman*),leftmargin=1.9em,itemsep=2pt,topsep=3pt]
\item \emph{List every theorem your proof uses, and say where in this module each appears.} The question is mechanical, takes ninety seconds, and is almost impossible to answer without having read the argument rather than copied it.
\item \emph{Prove the decomposition $\mathbb{R}^{n}=\operatorname{im}A\oplus\ker A$.} This is the whole content, and it is where a student who has understood the geometry will go.
\item \emph{What changes if $A^{2}=2A$?} The eigenvalues become $0$ and $2$, and the identity becomes $\operatorname{tr}(A)=2\operatorname{rank}(A)$. A student who sees the projection structure answers immediately; a student who memorised the eigenvalue argument must redo it.
\end{enumerate}

\textbf{Diagnosis.} This is the failure mode that correctness checking cannot see and that detectors cannot see either, because there is no error to detect. The answer is \emph{out of the zone}: it lies beyond the student's available mathematics, so it cannot be integrated into anything, and its correctness is precisely what prevents anyone from noticing. Vygotsky's zone of proximal development \citep{vygotsky1978} is usually invoked to argue for more support; here it argues for \emph{less} answer, of the right kind.

\textbf{Redesign.} Restrict the tools explicitly. ``Prove this using only rank--nullity and the decomposition of $V$; you may not use eigenvalues.'' Restriction is not artificial: it is how mathematics is actually done, where the available machinery is a fact of the situation. Add a standing requirement that every submitted proof carry a one-line annotation per step naming the result used, and check the annotation rather than the conclusion.

\subsection{When the model is the mathematics}

\begin{episode}{Episode 3. A diagnostic test in a probability course}
\textbf{Task.} A test for a condition has sensitivity $0.99$ and specificity $0.95$. The prevalence in the population tested is $1$ in $1000$. A patient tests positive. What is the probability that the patient has the condition? Justify your model.

\textbf{What arrives.} Fluently phrased prose, of which the following two forms are typical. Either a confident ``approximately $99\%$, since the test is $99\%$ accurate'', or a correct Bayesian computation---$0.99\cdot 0.001/\left(0.99\cdot 0.001+0.05\cdot 0.999\right)\approx 0.0194$---presented without any statement of what the numbers mean or which population the prevalence refers to.
\end{episode}

The arithmetic here is the least interesting part of the problem, and it is the only part that the machine's fluency makes salient. The mathematics is the modelling: the choice of reference class, the interpretation of sensitivity and specificity as conditional probabilities in a specified direction, the assumption that the patient is a random draw from the prevalence population (which is false for a patient who has been referred for testing because of symptoms), and the decision of whether to treat the two error rates as properties of the test or of the testing situation.

Four probes make the modelling visible.

\begin{enumerate}[label=(\roman*),leftmargin=1.9em,itemsep=2pt,topsep=3pt]
\item \emph{State the sample space, the conditioning event, and the reference class before computing anything.} This is the assumption ledger, and it must precede the number.
\item \emph{The test is repeated independently and is positive again. What is the posterior now, and what did ``independently'' mean?} The second positivity raises the posterior to about $0.28$; the word ``independently'' is doing enormous work, and the errors of a real assay are correlated.
\item \emph{At what prevalence does the posterior exceed one half?} Solving $0.99p/\left(0.99p+0.05(1-p)\right)=0.5$ gives $p\approx 0.048$. The answer reframes the problem: the test is informative about individuals only in populations where the condition is not rare, which is a statement about screening policy, not about arithmetic.
\item \emph{A clinician says ``the test is $95\%$ accurate, so a positive means it is probably there''. Locate the error in one sentence.} The base-rate fallacy, named and diagnosed, is a transferable competence; the number is not.
\end{enumerate}

\textbf{Diagnosis.} Here the delivered answer may be numerically correct and pedagogically worthless, because the object of assessment is a chain of modelling decisions that the answer performs silently. This is the case that defeats the intuition that ``if the answer is right, the student probably understands''. The right answer is compatible with not having noticed that a model was chosen at all.

\textbf{Redesign.} Require the ledger before the computation, mark the ledger, and add a perturbation: the same question with a prevalence of $1$ in $20$, and with a symptomatic rather than a screened patient. A model that can be re-run under changed assumptions is being used as an instrument of thought; a model that produces the number is being used as an oracle. The difference is entirely in what the task asks for.

\subsection{Auditing a proof whose only flaw is the concept}

\begin{episode}{Episode 4. Uniform convergence, in reverse}
\textbf{Task.} The following claim and ``proof'' are circulated. Decide whether the proof is correct; if not, identify the first unjustified line and repair or refute the claim.

\smallskip
\noindent\emph{Claim.} If $(f_{n})$ is a sequence of continuous functions on $[0,1]$ converging pointwise to $f$, then $f$ is continuous.

\noindent\emph{Proof.} Let $\varepsilon>0$ and $x_{0}\in[0,1]$. Since $f_{n}(x)\to f(x)$ for every $x$, choose $N$ such that $|f_{n}(x)-f(x)|<\varepsilon/3$ for all $n\ge N$ and all $x\in[0,1]$. Fix such an $n$. Since $f_{n}$ is continuous at $x_{0}$, choose $\delta>0$ such that $|f_{n}(x)-f_{n}(x_{0})|<\varepsilon/3$ whenever $|x-x_{0}|<\delta$. Then for such $x$,
\[
|f(x)-f(x_{0})|\le |f(x)-f_{n}(x)|+|f_{n}(x)-f_{n}(x_{0})|+|f_{n}(x_{0})-f(x_{0})|<\varepsilon . \qquad\square
\]
\end{episode}

The proof fails at a single phrase: ``and all $x\in[0,1]$''. Pointwise convergence gives, for each $x$, a threshold $N$ that may depend on $x$; the argument then chooses $n$ once and applies the estimate at a \emph{different} point $x$, which requires the threshold to be uniform. The claim, meanwhile, is false: $f_{n}(x)=x^{n}$ converges pointwise on $[0,1]$ to a function that is $0$ on $[0,1)$ and $1$ at $1$.

This episode is the strongest argument in the paper for the audit task, because the error is not random. It is the canonical error, the one that the concept of uniform convergence exists to prevent, produced in the exact form that a fluent generator of plausible proofs will produce it: locally coherent, globally invalid at precisely the joint that the course is about. A student who can find the flaw has understood the concept. A student who cannot has not, whatever the model said.

The probes are correspondingly direct. \emph{Which symbol's dependence on which other symbol is at issue?} \emph{Does the argument become correct if ``pointwise'' is replaced by ``uniformly''?} (It does, and saying why is the definition.) \emph{Construct the counterexample, and say at which point the convergence fails to be uniform.} \emph{Write a correct statement that the flawed proof does establish.} That last question is the most valuable, because it converts a refutation into a positive result and forces the student to see what the hypotheses were doing.

\textbf{Redesign.} Give three proofs of the same false claim: one with the flaw above, one that is circular, and one that is valid for a different statement. Ask which is which. Then ask for the theorem that \emph{would} be true if the hypothesis were strengthened, and for the weakest strengthening that suffices.

\subsection{The number that is not the answer}

\begin{episode}{Episode 5. Convergence of an iterative solver}
\textbf{Task.} For $A=\begin{pmatrix}1&1\\ 1&1+10^{-8}\end{pmatrix}$ and a suitable right-hand side, a student runs an iterative method, observes that the relative residual falls below $10^{-10}$, and reports that the computed solution is accurate to ten digits. Is the report defensible?
\end{episode}

It is not. For this matrix $\kappa_{2}(A)\approx 4\times 10^{8}$, and the standard bound
\[
\frac{\lVert e_{k}\rVert}{\lVert x\rVert}\;\le\;\kappa_{2}(A)\,\frac{\lVert r_{k}\rVert}{\lVert b\rVert}
\]
permits a relative error as large as $0.04$ at the moment the residual reaches $10^{-10}$. The residual measures how well $x_{k}$ satisfies the equation; the error measures how far $x_{k}$ is from the solution, and the two are related only through the conditioning of the problem. A small residual is a statement about the left-hand side of that inequality and says nothing about the right.

The pedagogical interest lies in what a conversational model does with the question. Asked ``does this iteration converge?'', it answers from the residual history, because that is what the visible artefact contains, and the answer is fluent, confident and wrong in a way that is invisible to a student who has not yet met the distinction. Asked instead ``give me a bound on the error'', it may produce the inequality correctly and still not tell the student that the inequality is the point.

Probes: derive the bound; construct a right-hand side for which a residual of $10^{-10}$ conceals a relative error of order $10^{-2}$; explain why GMRES can stagnate on a non-normal matrix while the residual decreases; state what a preconditioner changes and what it does not. The last two questions cannot be answered by pattern completion, because the answer to each is a statement about the failure of an intuition rather than a procedure.

\textbf{Diagnosis.} In numerical mathematics the fast-food answer has a distinctive form: it is a \emph{number}, produced by a computation whose conditions of validity are not displayed. The student receives a value, and what was to be learned was the relation between the value and the truth.

\textbf{Redesign.} Require every computational report to carry three things besides the result: an a posteriori bound, an estimate of the conditioning of the problem, and one constructed case in which the stopping criterion would have lied. The third requirement is the one that changes behaviour, because it cannot be satisfied by running the code.

\begin{table}[t]
\centering
\caption{The five episodes in the schema of Figure~\ref{fig:dep}: what the delivered answer supplies, which dependency it severs, and the redesign that makes the dependency assessable.}
\label{tab:episodes}
\footnotesize
\setlength{\tabcolsep}{4pt}
\renewcommand{\arraystretch}{1.18}
\begin{tabularx}{\textwidth}{@{}L{3.0cm}L{2.7cm}L{3.1cm}Y@{}}
\toprule
\textbf{Episode} & \textbf{Supplied} & \textbf{Severed} & \textbf{Redesign} \\
\midrule
1. $\varepsilon$--$\delta$ & A correct two-regime estimate & Logical: the conditional structure, and why the constant is a bound on the other factor & Numeric $\delta$-building first; hunt the constant; one oral defence \\
2. $\operatorname{tr}A=\operatorname{rank}A$ & A valid proof using later theory & Local: diagonalisability, similarity-invariance of trace; personal: the geometry of a projection & Tool restriction; per-step annotation naming the result used \\
3. Diagnostic test & A number, fluent and possibly correct & Modelling: reference class, direction of the conditionals, independence & Assumption ledger before computation; perturbation of prevalence \\
4. Uniform convergence & A locally coherent proof of a false claim & Epistemic: the warrant, and the quantifier that had to be uniform & Audit three proofs; repair the claim; find the weakest sufficient hypothesis \\
5. Iterative solver & A residual, reported as accuracy & Modelling and epistemic: residual versus error, conditioning & A posteriori bound, conditioning estimate, constructed counter-case \\
\bottomrule
\end{tabularx}
\end{table}

Read down the ``Severed'' column and the episodes stop looking like five separate problems. They are five instantiations of one operation: the removal of a condition on which the result depends, in a medium where the removal leaves no mark. This is why the remedies are portable. A teacher who has understood why the $\min$ is there will design a better task in numerical analysis, and a teacher who has understood why the residual is not the error will design a better task in analysis, because both have understood that what is being taught is a relation and not a result.\section{What Is Lost: A Taxonomy with Evidence Grades}
\label{sec:harms}

Discussions of this topic tend to collapse distinct harms into a single complaint, with the result that neither the diagnosis nor the remedy can be sharp. Table~\ref{tab:harms} separates ten claims that are usually run together, and grades the evidence behind each. The grading is deliberately conservative. For large language models specifically, the literature is young, the follow-up periods are short, and the novelty of the intervention is a confound in almost every study; where a claim rests on an analogy with an earlier technology, the analogy is named.

\begin{table}[t]
\centering
\caption{Ten harms, their mechanisms, and the strength of the evidence. ``Strong'' denotes a substantial and consistent body of work; ``moderate'' a plausible and partly supported claim; ``emerging'' a small number of recent studies; ``theoretical'' a claim that follows from a model of learning without direct measurement.}
\label{tab:harms}
\scriptsize
\setlength{\tabcolsep}{4pt}
\renewcommand{\arraystretch}{1.13}
\begin{tabularx}{\textwidth}{@{}L{3.15cm}YL{3.9cm}L{2.3cm}@{}}
\toprule
\textbf{Harm} & \textbf{Mechanism} & \textbf{What one observes} & \textbf{Evidence} \\
\midrule
Fluency without understanding & Procedural templates acquired without the relational basis that would license transfer & Passes routine items; fails isomorphic items with one feature changed & Strong \\
Illusion of competence & Ease of processing misread as mastery; monitoring is fluency-driven & Confident predictions, poor calibration, little further study & Moderate \\
Metacognitive laziness & Delegation of monitoring as well as of production & Less self-explanation, weaker performance after withdrawal & Emerging \\
Atrophy under disuse & Construction skills decay when never exercised & Cannot produce what can be read & Strong by analogy; emerging direct \\
Weak error detection & No practice in auditing arguments & Accepts plausible falsehoods, including one's own & Emerging \\
Assessment invalidity & The product no longer indexes the process & Grade inflation; divergence between coursework and viva & Strong in logic; weak in measurement \\
Curriculum narrowing & What can be auto-marked is what gets taught & Decline of proof, modelling and open tasks & Moderate; strong historical analogy \\
Inequity of judgement & Equal access to tools, unequal access to the competence to use them & Tools accelerate those already able to check them & Emerging \\
Erosion of the study group & A private oracle replaces public argument & Fewer arguments; fewer corrections & Theoretical \\
Damage from integrity regimes & Students treated as suspects; concealment becomes rational & Disengagement; use driven underground & Moderate \\
\bottomrule
\end{tabularx}
\end{table}

Two rows deserve comment.

The narrowing of the curriculum is the harm most likely to outlast the current technology, because it operates through institutions rather than individuals. If assessment must be automatable at scale---and in large modules it must---then the tasks that survive are those with checkable products, and the tasks that disappear are precisely those that carry the dependency: the proof, the model, the open investigation, the oral defence. This has happened before. The examination-driven narrowing of mathematics curricula in the late nineteenth century, discussed in Section~3.2, produced the same effect by the same route. The model is not the cause; the model is the occasion.

The damage from integrity regimes is the one most often overlooked, and it is a self-inflicted pedagogical wound. The integrity literature had already warned that detection-centred responses misdescribe the problem, which is a mismatch between what is assessed and what matters \citep{cotton2024}. When the institutional response to a new capability is detection, the message received by students is that the teacher's task is policing rather than teaching, and the rational student response is concealment. Concealment destroys the diagnostic information on which teaching depends: a teacher who cannot see what a student cannot do cannot teach that student. The integrity regime thus produces exactly the condition it was designed to prevent, namely invisible dependence.

\section{What Is Gained}
\label{sec:gains}

A review that catalogues only costs would be useless to the teacher who has to decide, on Monday, what to do.

The gains are real and they are not small. Feedback latency falls from days to seconds, which matters because feedback that arrives after the student has stopped thinking about the problem is largely wasted. Access becomes continuous: the student who is stuck at midnight is no longer stuck until Thursday. Language ceases to be a gatekeeper, which is not a minor matter in a discipline whose examinations are conducted in a second language for many students. The social cost of asking falls to zero, and for the substantial minority who will not raise a hand in a lecture theatre, this is the difference between asking and not asking.

There is also a genuine pedagogical possibility that predates the technology and has finally become cheap. Bloom's ``two sigma problem'' named the gap between group instruction and individual tutoring, and attributed the advantage of tutoring largely to feedback, correction and the management of the learner's time \citep{bloom1984}. A well-designed conversational tutor is the first artefact in fifty years that could plausibly narrow that gap at scale, and the randomised evidence that it can is beginning to appear \citep{kestin2024}. That it also can widen the gap, by substituting for the learner's work rather than supporting it, is the reason design matters and the reason the same technology appears on both sides of this review.

For teachers the gains are equally concrete, and less discussed. Item generation, the production of variants, the drafting of feedback, the construction of worked examples at several levels of detail, the translation of a problem into a second language, the generation of counterexamples for a discussion: all of this is labour that consumes the hours in which a teacher would otherwise think about students. The risk is symmetrical to the student's risk. A teacher who delegates the design of the task has delegated the pedagogy, and the pedagogy is the part that cannot be outsourced without loss.

\section{Six Design Principles, and Their Instruments}
\label{sec:remedies}

If the harm is the severance of dependency, the remedy is to make dependency the object of instruction and of assessment. Two established bodies of work give the general form of that remedy: constructive alignment, which requires that what is assessed match what is intended to be learned \citep{biggs1996}, and assessment for learning, which treats the assessment as an occasion for teaching rather than a verdict on it \citep{black1998}. That formulation is abstract, so what follows is deliberately concrete: six principles, each with instruments that can be adopted in a module next semester, and an honest statement of what each costs.

\subsection{Delay the product}

The single most effective intervention is to arrange for the answer to arrive after the attempt. This is Skinner's design decision, and it remains correct. In practice: hint ladders in which each rung must be requested and each request is logged; tool configurations that will discuss a problem but will not solve it; a classroom norm in which the model is asked for the next line and not for the solution; problem sets whose final answer is not the submitted object.

\subsection{Make the dependency visible}

Require the student to display what the answer conceals. A proof with a per-step annotation naming the result used, and whether that result is available in this module. An assumption ledger, written before any computation, listing the model, its idealisations and the reference class. A quantifier map for statements with more than one quantifier, drawn as a dependency diagram. A ``hypotheses inventory'' for a theorem: cross out each hypothesis in turn and say what fails. None of these is exotic; all of them are cheap to mark and hard to fake.

\subsection{Assess the process, not only the product}

The instruments here are well known and rarely used at scale because they are labour-intensive: the oral defence of a submitted solution, five minutes, chosen at random from the set; the two-stage examination, in which students first sit an individual paper and then re-attempt it in groups with a different weighting; the in-class handwritten problem, short enough to be feasible and unpredictable enough to be informative; the process portfolio, in which the record of failed attempts is marked as evidence.

The labour objection is real, and it has an answer that institutions rarely consider: assessment design is the teaching. A viva of five minutes per student in a cohort of two hundred is seventeen hours, which is a great deal; a viva for a sample of thirty, with the results used to validate the written assessment, is five hours and changes what students believe the assessment is about. The sampling version is usually sufficient, because its function is to make the incentive credible rather than to measure every student precisely.

\subsection{Design tasks the machine handles badly}

This is the most creative part of the work, and the most enjoyable. Tasks that survive the current generation of models tend to share a feature: the answer is not a text but a decision, a construction, or a judgement. Prove this using only these tools. Here are three proofs of a false statement; identify the flawed one. Construct a counterexample with these properties. Estimate this quantity to one significant figure and defend the estimate. Here is a model's solution to last week's problem; find the assumption it made silently. State the question that this result answers, and the question it does not answer. Reformulate this problem so that it becomes tractable, and say what you gave up.

None of these is machine-proof in perpetuity, and that is not the standard. The standard is that the task requires the student to exercise the judgement that the course exists to develop, and that a model's output, if used, becomes an object of that judgement rather than a substitute for it.

\subsection{Teach the instrument}

Refusing to teach the tool does not prevent its use; it prevents its competent use. The competences are specific and teachable: formulating a request precisely enough that a failure is informative; checking an output against a case one can compute by hand; identifying the assumption that a fluent answer has made; recognising the register of confidence that accompanies an error; knowing when the tool should not be used at all. A short assessed exercise in which students must break the model---find an input on which it fails, characterise the failure, and explain why---does more for their mathematical maturity than a semester of prohibition, and it produces exactly the disposition the discipline wants: scepticism combined with the ability to specify what would settle the question.

\subsection{Protect time and climate}

The last principle is the one most resistant to instrument, and the most important. Mathematical understanding requires duration: the unresolved hour, the problem carried overnight, the argument that fails on Tuesday and works on Friday. Institutional design that fragments attention---short assessment cycles, constant notifications, a modular structure that never allows a single question to be pursued for a fortnight---is itself a fast-food design, independent of any technology. Protecting time means scheduling fewer things more deeply: one hard problem a week rather than twenty easy ones; a reading week that is actually for reading; a seminar in which a single proof occupies ninety minutes.

\begin{table}[t]
\centering
\caption{The six principles, with instruments, what each makes visible, and its cost. Costs are stated in the currency that matters to a module leader: staff hours, student resistance, and the risk of gaming.}
\label{tab:principles}
\footnotesize
\setlength{\tabcolsep}{4pt}
\renewcommand{\arraystretch}{1.15}
\begin{tabularx}{\textwidth}{@{}L{2.65cm}L{4.3cm}L{3.2cm}Y@{}}
\toprule
\textbf{Principle} & \textbf{Instrument} & \textbf{Makes visible} & \textbf{Cost and risk} \\
\midrule
Delay the product & Hint ladders; answer-withholding configuration; ``next line, not the solution'' & Whether the student can take a step unaided & Requires a tool that can be configured; students may route around it \\
Make dependency visible & Step annotation; assumption ledger; quantifier map; hypothesis inventory & Which results a step actually uses & Marking time; annotation can become ritual if not sampled \\
Assess the process & Five-minute viva; two-stage examination; in-class handwritten problem; process portfolio & Production rather than recognition & Staff hours; viva needs a defensible sampling protocol \\
Design resistant tasks & Tool-restricted proofs; audit of three proofs; counterexample construction; estimation; reformulation & Judgement, not recall & Design time; tasks decay as models improve \\
Teach the instrument & Break-the-model exercise; verification protocol; tool-use declaration & Whether the student can audit & Requires staff fluency; risks legitimising dependence \\
Protect time & One hard problem a week; genuine reading week; ninety-minute proof seminar & Depth of engagement & Curricular space; conflicts with modular structure \\
\bottomrule
\end{tabularx}
\end{table}

\begin{plainbox}{A problem set, before and after}
\small
\emph{Before.} Eight exercises from the textbook. Submit your solutions. Marked on correctness of the final line. Average submission: two pages, of which the student has produced perhaps a third.

\emph{After.} Three exercises, in three parts. (a) Solve and submit, with one line of annotation per step naming the result used. (b) For one of the three, submit an assumption ledger: what the problem assumes, what it does not, and what would change if one assumption were dropped. (c) For one of the three, take the model's solution (circulated by the lecturer), identify the first unjustified line, and either repair it or explain why it cannot be repaired. Marked on (a) 40\%, (b) 30\%, (c) 30\%, with a five-minute viva for a random third of the cohort.
\end{plainbox}

The ``after'' version takes longer to design and no longer to mark, because the annotation and the audit are easier to assess than a page of algebra whose provenance is unknown. What it changes is the object of assessment: from the production of a correct text to the demonstration of a relation.\section{The Teacher's Stance}
\label{sec:stance}

Teachers are being asked, in effect, to hold a position on a technology that changes faster than any policy can be written, in an institution whose assessment rules were designed for a world of paper. Four positions are available, and three of them are comfortable.

\emph{Prohibition} is the first. It has the merit of clarity and the defect of unenforceability: a rule that cannot be enforced teaches concealment, and concealment destroys the diagnostic information on which teaching depends. Its legitimate core should be preserved rather than abandoned, because there are occasions on which a competence must be demonstrated without assistance, and saying so plainly is not repression but honesty about what is being certified.

\emph{Technocratic embrace} is the second. It speaks the language of preparation for the future, of AI literacy, of the changing workplace, and it is not wrong about any of these. Its defect is that it quietly accepts the disappearance of the discipline's core as an inevitable consequence of progress, and it tends to substitute a competence in using tools for a competence in mathematics, which are different things that happen to share a vocabulary.

\emph{Fatalism} is the third, and it is the most common in practice, though rarely stated as a position. Students will use it anyway; the assessments cannot be policed; the models will only improve. Each clause is true and the conclusion does not follow, because it converts a design problem into a law of nature. Fatalism is attractive precisely because it relieves the teacher of the work of redesign, and the relief is paid for by the students who most need the teaching.

The fourth position, argued for here, is \emph{critical hospitality}. The tool is admitted into the house, not because its arrival is irresistible but because there are things it can genuinely do; and it is admitted on terms, with the household rules intact. Hospitality is not the same as surrender: a guest who rearranges the furniture is asked to stop. Three commitments define the position.

First, \emph{the answer is not the unit of instruction}. The unit is the relation between a question and a justified response. Every design decision follows from this one, including the decision to assess annotation, audit and defence rather than final lines.

Second, \emph{the student's difficulty is not an inefficiency to be optimised away}. It is the material. This is the hardest commitment to hold, because everything in the institutional environment, from module evaluation to student satisfaction to the teacher's own discomfort at watching someone struggle, pushes the other way. \citet{dehaene2020} puts the point in cognitive terms: attention, active engagement, feedback and consolidation are the ingredients of learning, and error is the signal that drives the fourth. Removing the error removes the signal.

Third, \emph{the tool must be an object of study and not only an instrument}. A student who has audited a model's proof, found the assumption it made, and constructed the case on which it fails, has learned mathematics and something about tools. A student who has used the same model to finish a problem set has learned neither.

\subsection{Virtues, and the modelling of slow thinking}

The stance is easier to state than to inhabit, and what sustains it is a set of professional dispositions rather than a policy.

\emph{Patience}, in the specific sense of the willingness to leave a question open in front of a class. This is a performance, and students learn from it: a teacher who says ``I do not know, let us see'' and then works, visibly and imperfectly, at the board, teaches more about what mathematics is than a teacher who produces a polished solution. \citet{collins1989} called this modelling, and placed it first in the sequence of cognitive apprenticeship---modelling, coaching, scaffolding, articulation, reflection, exploration. The model can scaffold. It cannot model, because it does not think, and it cannot require articulation or reward reflection.

\emph{Diagnostic attention}: the habit of asking what a wrong answer reveals rather than whether it is wrong. This is the competence that a private oracle most damages, because it depends on seeing the student's attempt, and the attempt is what the oracle removes.

\emph{Honesty about one's own use of tools.} Students detect inconsistency immediately. A teacher who forbids the calculator while relying on a computer algebra system, or who denounces the model while asking it to draft a reference letter, has no standing. The defensible line is not ``do not use tools'' but ``here is what you must be able to do without them, and here is why''.

\emph{Humility}, finally, about the history. Every generation of teachers has been certain that the new medium would destroy understanding, and every generation has been partly right and partly ridiculous. The television, the calculator, the search engine: each was said to end the discipline, and each was absorbed, at a cost that was real and was paid mostly by the students who had least support. The present case is unlikely to be the first exception to that pattern, and it is also unlikely to be costless.

\subsection{The climate of the classroom}

If dependency is a relation, the classroom is where it is either practised or not, and the climate of the classroom is therefore a pedagogical instrument rather than a background condition.

Three features seem to matter. The first is that error must be safe and not free: students should be able to be wrong without penalty to standing, and should not be able to be vague without being asked to be precise. Psychological safety without intellectual demand produces comfort; demand without safety produces silence. The second is that thinking should be public: the whiteboard, the seminar, the student at the front who is not yet sure. A private oracle is, among other things, a way of avoiding public thinking, and the avoidance is what the climate must make unnecessary. The third is that time should be visible: a ninety-minute seminar on one proof teaches something that no number of worked examples can teach, namely that mathematics is a thing one stays with.

This is where the comparison with short-form video becomes more than an analogy. \citet{ophir2009} found that heavy media multitaskers performed worse on a task of attentional control, and the mechanism proposed---a reduced ability to filter irrelevant information---is precisely the ability that a long proof demands. \citet{mark2008} quantified the cost of interruption in knowledge work at something of the order of twenty minutes to resume a task. A student whose studying is conducted in the intervals between notifications is not studying in a way that a three-hour theorem can survive. The remedy is not a lecture on willpower. It is a scheduled, protected, socially supported period in which the only thing available is the problem.

\begin{plainbox}{Three sentences a lecturer can use}
\small
``This problem is worth two hours and I expect you to be stuck for most of it; being stuck is the work.''\par
``You may use any tool you like, but you must be able to defend every line of what you submit, and I will ask you to.''\par
``If a tool gives you an answer you could not have checked, you do not yet have the answer.''
\end{plainbox}

\section{Limits, and a Research Agenda}
\label{sec:limits}

The argument of this review rests on a mechanism, supported by adjacent literatures, and on a set of teaching episodes that are analytical rather than empirical. Four limitations should be stated plainly.

The evidence on generative models in mathematics education is thin, recent, and short in follow-up. Most studies measure performance within a single task or a single semester; almost none measure the retention that the whole argument turns on. The capability of the tools is changing faster than the publication cycle, so a study of a 2023 model is a historical document by the time it appears. And the outcome measures available---marks, test scores---are exactly the measures that the argument says are insensitive to the harm.

The historical argument is vulnerable in a different way. Continuity is easy to assert and hard to demonstrate: the claim that the abbaco rule, the crammer's technique, the online answer key and the conversational model are the same arrangement is an interpretive claim, and a sceptical historian could reasonably insist on the differences. The claim is offered as a frame that generates questions, not as a finding.

What would settle the questions is a research programme of a particular shape: longitudinal, discipline-specific, and designed around dependency rather than around marks.

\begin{enumerate}[label=(\arabic*),leftmargin=1.8em,itemsep=2pt,topsep=3pt]
\item Does the pattern of tool use in the first year predict performance in the third, controlling for prior attainment? This is the central question, and it requires cohort data that almost nobody is collecting.
\item Which task features make dependency visible at scale, and can they be scored reliably enough for large modules?
\item Do answer-withholding interfaces produce learning that transfers to unaided performance six months later, or only to the tasks on which they were trained?
\item Who is harmed most? The plausible hypothesis---that students with weaker prior knowledge and less access to informed judgement are harmed most, while stronger students are accelerated---has not been tested with adequate power.
\item What happens to the teacher's diagnostic skill when the student's attempt is never visible? This is a question about faculty development, and it has no literature at all.
\item What becomes of proof as a social form? If the audience for a proof is a model that will accept anything plausible, the practice of justification loses its disciplinary function, and the consequences for the training of mathematicians would be severe.
\end{enumerate}

\section{Conclusion}

The complaint against fast-food education is not a complaint against speed. It is a complaint against a transaction in which a result changes hands while the relations that made it a result stay behind. Mathematics is unusually exposed to this transaction because its products are so portable: a number, a formula, a proof, all of them copyable, none of them carrying the conditions of their own validity. Every technology in the long history reconstructed here widened the lane by removing one more of those conditions from the student's path, and the conversational model removed the last one, which was the need to formulate the question.

The remedy follows from the diagnosis, and it is not a remedy that can be bought. It consists in designing tasks in which the dependency is the thing assessed, in configuring tools so that they withhold, in making thinking public and slow, and in holding a stance that admits the instrument without surrendering the discipline. All of this is more work than prohibition and more work than surrender, which is why both of the easy positions will remain popular.

There is a version of the future in which the model is simply better than the student at everything the course assesses, and the course continues to assess it. That future is not a failure of the technology. It is a failure of the assessment, and it is available to us now, without any new model, in every module where the final answer is the only thing marked.

The alternative is unglamorous and specific. A student at a whiteboard, three lines into an argument that is not working, a teacher who does not intervene, a room that is willing to wait. Nothing is delivered. Something is learned.

\end{document}